\documentclass[11pt,a4paper]{article}
\usepackage[T1]{fontenc}
\usepackage{lmodern}
\usepackage{amsmath,amssymb,amsthm}
\usepackage[margin=30mm]{geometry}
\usepackage[hidelinks]{hyperref}
\newtheorem{theorem}{Theorem}[section]
\newtheorem{proposition}[theorem]{Proposition}
\newtheorem{lemma}[theorem]{Lemma}
\newtheorem{corollary}[theorem]{Corollary}
\theoremstyle{definition}
\newtheorem{definition}[theorem]{Definition}
\theoremstyle{remark}
\newtheorem{remark}[theorem]{Remark}
\newcommand{\PP}{\mathbb P}
\newcommand{\OO}{\mathcal O}
\newcommand{\II}{\mathcal I}
\newcommand{\EE}{\mathcal E}
\newcommand{\Sym}{\operatorname{Sym}}
\title{Lefschetz Properties of Hartshorne--Rao Modules of Curves on Rational Normal Scrolls}

\author{Davide Franco}

\date{}

\begin{document}

\maketitle
\begin{abstract}
We study the Weak and Strong Lefschetz Properties of the Hartshorne--Rao modules of curves on smooth rational normal surface scrolls over an algebraically closed field of characteristic zero. We prove that the Weak Lefschetz Property always holds and compute the ranks of all iterated multiplication maps by a general linear form. We obtain a necessary and sufficient numerical condition for the Strong Lefschetz Property in terms of the divisor class of the curve and the splitting type of the scroll. In particular, balanced scrolls are characterized by the validity of the Strong Lefschetz Property for the Rao modules of all their smooth irreducible curves. The proof uses the kernels of iterated contraction operators on symmetric powers of a rank-two vector bundle and the resolutions of powers of binary complete intersection ideals.
\end{abstract}



\section{Introduction}
\label{sec:introduction}

The Weak and Strong Lefschetz Properties originate in the algebraic study of phenomena related to the Hard Lefschetz Theorem. A classical result of Stanley \cite{Stanley} establishes the Strong Lefschetz Property for monomial Artinian complete intersections in characteristic zero. The systematic study of these properties for Artinian graded algebras was developed, in particular, by Harima, Migliore, Nagel and Watanabe \cite{HMNW}. Further developments concerning ideals of general forms and the prevalence of the WLP were obtained by Migliore and Mir\'o-Roig \cite{MMR}. The work of Migliore, Mir\'o-Roig and Nagel \cite{MMRN} on monomial ideals and almost complete intersections illustrates the subtle dependence of Lefschetz properties on numerical parameters. For a broader account of the subject and its connections with geometry and combinatorics, we refer to \cite{MNsurvey,HarimaBook}.

The same maximal-rank questions arise naturally for finite length graded modules. If $M$ is such a module over a polynomial ring, the Weak Lefschetz Property (WLP) requires multiplication by a general linear form $L$ to have maximal rank between every pair of consecutive graded components. The Strong Lefschetz Property (SLP) requires the analogous assertion for every positive power of $L$. In the case of the Hartshorne--Rao module
\[
 M(C)=\bigoplus_{t\in\mathbb Z}H^1(\PP^r,\II_C(t))
\]
of a locally Cohen--Macaulay projective curve $C$, these conditions relate the geometry of the curve to the multiplication structure of its deficiency module. In $\PP^3$, this module also plays a fundamental role in liaison theory; see \cite{MiglioreLiaison}.

Recent work of Migliore, Nagel, Peterson and Teixeira Turatti \cite{MNPT} investigates these questions for curves in $\PP^3$. Among other results, they establish the WLP for curves on a smooth quadric surface and exhibit geometric configurations for which the WLP fails. In the same work, the question is raised as to whether a union of skew lines on a quadric surface satisfies the SLP \cite{MNPT}[Question 6.3]. This suggests studying how the geometry of a containing surface governs the Lefschetz properties of the Rao module.

In this paper we consider smooth rational normal surface scrolls and study the Lefschetz Properties for the Rao module of locally Cohen--Macaulay curves on these surfaces.  We take this setting as the starting point for a study of the ranks of multiplication by powers of a general linear form. In particular, we recall the necessary cohomological descriptions in Section~\ref{sec:rao} in order to make our arguments self-contained.

Our main results can be summarized as follows. Let $S=S(a,b)\subset\PP^{a+b+1}$, with $1\leq a\leq b$, be a smooth rational normal surface scroll over an algebraically closed field of characteristic zero. Write $H$ for its hyperplane class and $F$ for the class of a ruling. For a nonzero effective divisor $C\sim uH+vF$, set $w=\max\{v,2-a-b-v\}$. Then:
\begin{enumerate}
\item The module $M(C)$ always satisfies the WLP (Theorem~\ref{thm:wlp}).
\item The scroll is balanced, i.e., $a=b$, if and only if the Rao module of every smooth irreducible curve on it satisfies the SLP  (Theorem~\ref{thm:balanced})  .
\item Even when the scroll is unbalanced, the module $M(C)$ satisfies the SLP if and only if there is no integer $n\geq1$ such that
\[
 na+b+2\leq w\leq nb+a
\]
(Corollary~\ref{cor:slp-curves}).
\end{enumerate}
The latest inequalities imply that, when the scroll is unbalanced, most of the divisors have the Rao module which do not satisfy SLP (Proposition~\ref{prop:thresholds}).
In addition, Theorem~\ref{thm:rank} gives the rank of every iterated Lefschetz map in the normalized module. Thus the results provide quantitative information even when the SLP fails.

The distinction between the weak and strong properties has a geometric explanation. After passing to dual spaces, multiplication by a linear form becomes contraction by a nowhere vanishing section of $\EE=\OO_{\PP^1}(a)\oplus\OO_{\PP^1}(b)$. For an iterated contraction of order $m$ on $\Sym^n\EE^\vee$, the kernel is naturally isomorphic to
\[
 (\det\EE^\vee)^{\otimes(n-m+1)}\otimes\Sym^{m-1}\EE^\vee.
\]
For $m=1$ this is a line bundle, whose cohomology on $\PP^1$ immediately yields the WLP. For higher powers, the splitting type of the kernel becomes relevant. A further reduction to multiplication maps starting in the initial nonzero degree identifies the obstruction with the graded components of powers of a binary complete intersection ideal. This yields the numerical criterion above. In particular, on an unbalanced scroll the SLP eventually fails as the normalized parameter increases, but it may hold again after its first failure.

The paper is organized as follows. Section~\ref{sec:rao} recalls the geometry of scrolls and describes the normalized Rao modules. Section~\ref{sec:polarization} establishes the kernel formula for iterated contraction. Sections~\ref{sec:wlp} and~\ref{sec:slp} establish the weak and strong Lefschetz results, respectively. Section~\ref{sec:balanced} derives the characterization of balanced scrolls, determines the numerical thresholds for failure of the SLP and gives examples.

	\vskip 4mm
\noindent {\bf Acknowledgments}: I thank Giovanna Ilardi for many discussions regarding Lefschetz properties and for drawing my attention to the questions raised in \cite{MNPT}, from which originates the present paper. 

\section{Rational normal scrolls and Rao modules}
\label{sec:rao}

Throughout the paper, we work over an algebraically closed field $k$ of characteristic zero. Let
\[
 S=S(a,b)\subset\PP^{a+b+1},\qquad 1\leq a\leq b,
\]
be a smooth rational normal surface scroll. Set $d=a+b$ and write
\[
 S=\PP(\EE),\qquad \EE=\OO_{\PP^1}(a)\oplus\OO_{\PP^1}(b),
\]
using the quotient convention for projectivization. Let $\pi:S\to\PP^1$ be the natural projection. We denote by $H$ the tautological divisor class, corresponding to the hyperplane class of the given embedding, and by $F$ the class of a fiber of $\pi$.
For the standard facts on ruled surfaces, see \cite[Chapter V, Section 2]{Hartshorne}. Recall that
\[
 \operatorname{Pic}(S)=\mathbb ZH\oplus\mathbb ZF,
 \qquad H^2=d,\quad H\cdot F=1,\quad F^2=0.
\]
Moreover, the canonical class is
\begin{equation}\label{eq:canonical}
 K_S=-2H+(d-2)F.
\end{equation}
It is well known that the scroll $S$ is arithmetically Cohen--Macaulay (see for instance \cite{EH}). 

\subsection{Reduction of the Rao module}
Let $C\subset S$ be a nonzero effective divisor of class $C\sim uH+vF$. Its Hartshorne--Rao module is the finite length graded module
\[
 M(C)=\bigoplus_{t\in\mathbb Z}H^1(\PP^{d+1},\II_C(t))
\]
over $R=k[x_0,\ldots,x_{d+1}]$. For every integer $v$, introduce the graded $R$-module
\begin{equation}\label{eq:normalized-module}
 M_v=\bigoplus_{n\in\mathbb Z}H^1(S,\OO_S(nH-vF)).
\end{equation}
 We use the convention $M(s)_n=M_{n+s}$ for grading shifts.

\begin{proposition}\label{prop:rao-reduction}
Let $C\subset S$ be an effective divisor of class $uH+vF$. Then there is an isomorphism of graded $R$-modules
\[
 M(C)\simeq M_v(-u).
\]
In particular, up to a grading shift, the Rao module depends only on $v$ (for the fixed embedded scroll).
\end{proposition}
\begin{proof}
Let us consider the short exact sequence
\[
 0\longrightarrow\II_S(t)\longrightarrow\II_C(t)
 \longrightarrow\OO_S(tH-C)\longrightarrow0,
\]
where the last sheaf is viewed as a sheaf on the ambient projective space. The ACM property of $S$ gives
\[
 H^1(\PP^{d+1},\II_C(t))\simeq H^1(S,\OO_S(tH-C)),
\]
hence we have
\[
 M(C)_t\simeq H^1(S,\OO_S((t-u)H-vF))=(M_v)_{t-u}.
\]
Taking the direct sum proves the assertion.
\end{proof}

\begin{definition}
A finite length graded $R$-module $M$ has the Weak Lefschetz Property (WLP) if, for a general $L\in R_1$, every map $L:M_n\to M_{n+1}$ has maximal rank. It has the Strong Lefschetz Property (SLP) if, for a general $L\in R_1$, every map $L^m:M_n\to M_{n+m}$, with $m\geq1$, has maximal rank.
\end{definition}
Both properties are invariant under grading shifts. Thus Proposition~\ref{prop:rao-reduction} reduces their study to the modules $M_v$.

\subsection{Serre duality and normalization}
For a finite length graded module $M$, let $M^\vee$ denote its graded $k$-dual, defined by
\[
 (M^\vee)_n=\operatorname{Hom}_k(M_{-n},k),
 \qquad (r\varphi)(x)=\varphi(rx).
\]
Both Lefschetz properties are invariant under graded duality, since the corresponding multiplication maps are transposes with degrees reversed.

\begin{proposition}\label{prop:duality}
For every integer $v$, there is an isomorphism of graded $R$-modules
\[
 M_v^\vee\simeq M_{2-d-v}(-2).
\]
Consequently, $M_v$ satisfies WLP (respectively, SLP) if and only if $M_{2-d-v}$ does.
\end{proposition}
\begin{proof}
By Serre duality and \eqref{eq:canonical}, there are perfect pairings
\begin{multline*}
 H^1(S,\OO_S(nH-vF))\otimes
 H^1(S,\OO_S((-n-2)H+(v+d-2)F))\\
 \longrightarrow H^2(S,\OO_S(K_S))\xrightarrow{\operatorname{tr}} k.
\end{multline*}
Setting $v'=2-d-v$ and writing $^*$ for the ordinary vector space dual, we obtain
\begin{equation}\label{eq:duality}
 ((M_v)_n)^*\simeq (M_{v'})_{-n-2}.
\end{equation}

In graded degree $j$, they read
\[
 (M_v^\vee)_j=((M_v)_{-j})^*\simeq(M_{v'})_{j-2},
\]
which proves the stated isomorphism.
\end{proof}

\begin{lemma}\label{lem:vanishing}
The following statements hold:
\begin{enumerate}
\item $(M_v)_{-1}=0$ for every $v\in\mathbb Z$;
\item if $v\leq1$, then $(M_v)_n=0$ for every $n\geq0$;
\item if $v\geq1-d$, then $(M_v)_n=0$ for every $n\leq-2$;
\end{enumerate}
\end{lemma}
\begin{proof}
We distinguish three ranges of the integer $n$, according to the
cohomology of the restriction of $\OO_S(nH-vF)$ to the fibers of $\pi$.
Recall that $\OO_S(F)=\pi^*\OO_{\PP^1}(1)$, whereas the restriction of
$\OO_S(H)$ to any fiber $F_x=\pi^{-1}(x)$ is $\OO_{\PP^1}(1)$.
Consequently,
\[
 \OO_S(nH-vF)|_{F_x}\simeq\OO_{\PP^1}(n).
\]
In particular, the integer $v$ does not affect the fiber cohomology.

\smallskip
\noindent\emph{(1) The case $n=-1$.}
Both $H^0(F_x,\OO_{F_x}(-1))$ and $H^1(F_x,\OO_{F_x}(-1))$
vanish for every $x\in\PP^1$. It follows that
\[
 \pi_*\OO_S(-H-vF)=0,\qquad
 R^1\pi_*\OO_S(-H-vF)=0.
\]
Recall that for a line bundle $\mathcal L$ on $S$ the low-degree
terms of the Leray spectral sequence give an exact sequence
\[
 0\longrightarrow H^1(\PP^1,\pi_*\mathcal L)
 \longrightarrow H^1(S,\mathcal L)
 \longrightarrow H^0(\PP^1,R^1\pi_*\mathcal L)
 \longrightarrow 0,
\]
where the last zero follows from the vanishing of $H^2$ on the base.
Applying this to $\mathcal L=\OO_S(-H-vF)$ proves $(M_v)_{-1}=0$.

\smallskip
\noindent\emph{(2) The case $n\geq0$.}
The projective bundle formula gives
$\pi_*\OO_S(nH)=\Sym^n\EE$ (compare with \cite{Hartshorne}[Exercise III, 8.4]). Moreover, $R^1\pi_*\OO_S(nH)=0$,
since $H^1(\PP^1,\OO_{\PP^1}(n))=0$ for $n\geq0$.
The projection formula  therefore yields
\[
 \pi_*\OO_S(nH-vF)=\Sym^n\EE\otimes\OO_{\PP^1}(-v),
 \qquad R^1\pi_*\OO_S(nH-vF)=0.
\]
The Leray sequence above identifies $(M_v)_n$ with the first
cohomology of this direct image. Since $\EE$ is the direct sum of
 two line bundles, its $n$-th symmetric power splits as
\[
 \Sym^n\EE\simeq\bigoplus_{i=0}^n
 \OO_{\PP^1}((n-i)a+ib).
\]
Thus
\begin{equation}\label{eq:cohomology-splitting}
 (M_v)_n\simeq\bigoplus_{i=0}^n
 H^1(\PP^1,\OO_{\PP^1}(na+i(b-a)-v)).
\end{equation}
On $\PP^1$, Serre duality gives
$H^1(\OO_{\PP^1}(q))^*\simeq H^0(\OO_{\PP^1}(-q-2))$,
so the first cohomology vanishes precisely when $q\geq-1$.
If $v\leq1$, then, using $n\geq0$ and $b\geq a\geq1$,
\[
 na+i(b-a)-v\geq -v\geq-1
 \qquad (0\leq i\leq n).
\]
Every summand in \eqref{eq:cohomology-splitting} therefore vanishes.

\smallskip
\noindent\emph{(3) The case $n\leq-2$.}
Rather than computing the higher direct image in negative degrees,
we use Proposition~\ref{prop:duality}. Set $v'=2-d-v$ and $n'=-n-2$.
Then (\ref{eq:duality}) gives
\[
 ((M_v)_n)^*\simeq (M_{v'})_{n'}.
\]
The hypothesis $v\geq1-d$ is equivalent to $v'\leq1$ and $n\leq -2$ is equivalent to $n'\geq0$.
Thus the second assertion, applied to $v'$ and $n'$, shows that
$(M_{v'})_{n'}=0$. Since a finite-dimensional vector space vanishes
if and only if its dual vanishes, we obtain $(M_v)_n=0$, as desired.
\end{proof}

\begin{remark}\label{Remark}
Combining (1) and (3), we obtain the vanishing of $(M_v)_n$ for
all $n<0$ whenever $v\geq1-d$. In particular, since $d=a+b\geq2$,
this applies to every $v\geq2$, the range to which we shall reduce
our study of the Lefschetz properties.
\end{remark}

\begin{corollary}\label{cor:acm}
The module $M_v$ is zero if and only if
\[
 1-d\leq v\leq1.
\]
Consequently, a nonzero effective divisor $C\sim uH+vF$ on $S$ is arithmetically Cohen--Macaulay if and only if $v$ belongs to this interval.
\end{corollary}
\begin{proof}
By definition, $M_v=0$ if and only if $(M_v)_n=0$ for every
integer $n$. Suppose first that $1-d\leq v\leq1$. We distinguish
three ranges of degrees:
\begin{itemize}
\item Since $v\leq1$, Lemma~\ref{lem:vanishing}(2) gives
$(M_v)_n=0$ for every $n\geq0$.
\item By Lemma~\ref{lem:vanishing}(1), $(M_v)_{-1}=0$,
independently of $v$.
\item Since $v\geq1-d$, Lemma~\ref{lem:vanishing}(3) gives
$(M_v)_n=0$ for every $n\leq-2$.
\end{itemize}
These three ranges exhaust all integers, hence $M_v=0$.

Conversely, suppose that $v$ lies outside the interval $[1-d,1]$.
If $v\geq2$, formula~\eqref{eq:cohomology-splitting} with $n=0$
gives
\[
 \dim_k(M_v)_0=h^1(\PP^1,\OO_{\PP^1}(-v))=v-1>0.
\]
If $v\leq-d$, set $v'=2-d-v\geq2$. By
formula (\ref{eq:duality}), applied in degree $-2$, we have
\[
 ((M_v)_{-2})^*\simeq(M_{v'})_0.
\]
The preceding computation, applied to $v'$, yields
\[
 \dim_k(M_v)_{-2}=v'-1=1-d-v>0.
\]
Thus in either case at least one graded component of $M_v$ is
nonzero, proving the converse.

Finally, the assertion for $C$ follows from
Proposition~\ref{prop:rao-reduction} and the ACM criterion for a
locally Cohen--Macaulay projective curve.
\end{proof}

\subsection{The Hilbert function}
In view of Proposition~\ref{prop:duality} and Corollary~\ref{cor:acm}, it suffices to study $M_v$ for $v\geq2$. For an integer $x$, set $[x]_+=\max\{x,0\}$.

\begin{proposition}\label{prop:hilbert-function}
Assume $v\geq2$. Then the Hilbert function of $M_v$ is given by
\begin{equation}\label{eq:hilbert-function}
 h_v(n):=\dim_k(M_v)_n=\sum_{i=0}^n[v-1-na-i(b-a)]_+
\end{equation}
for $n\geq0$, whereas $h_v(n)=0$ for $n<0$. In particular, its nonzero graded components occur precisely in the range
\[
 0\leq n\leq\left\lfloor\frac{v-2}{a}\right\rfloor.
\]
\end{proposition}
\begin{proof}
Formula~\eqref{eq:hilbert-function} follows from \eqref{eq:cohomology-splitting} and the identity $h^1(\PP^1,\OO_{\PP^1}(q))=[-q-1]_+$. The vanishing in negative degrees follows from the Remark (\ref{Remark}). Since $b-a\geq0$, the sum is positive exactly when its first summand is positive, that is, when $na\leq v-2$.
\end{proof}

Recall that for a line bundle $\mathcal L$ on $S$ the low-degree
terms of the Leray spectral sequence give an exact sequence
\[
0\longrightarrow H^1(\PP^1,\pi_*\mathcal L)
\longrightarrow H^1(S,\mathcal L)
\longrightarrow H^0(\PP^1,R^1\pi_*\mathcal L)
\longrightarrow 0.
\]
Applying this to $\mathcal L=\OO_S(nH-vF)$, with $n\geq 0$, proves 
\begin{equation}\label{eq:defM}
(M_v)_{n}=  H^1(\PP^1,\mathcal  \Sym^n\EE\otimes\OO_{\PP^1}(-v)).
\end{equation}
For later use, set $W_{v,n}=((M_v)_n)^*$. By Serre duality on $\PP^1$, for $n\geq0$ there is a natural identification
\begin{equation}\label{eq:dual-spaces}
 W_{v,n}\simeq H^0\bigl(\PP^1,\Sym^n\EE^*\otimes\OO_{\PP^1}(v-2)\bigr),
\end{equation}
where $\EE^*$ denotes the dual vector bundle.  The advantage of passing to these dual spaces is that multiplication by a linear form on $M_v$ can be interpreted as a contraction operator on symmetric powers of $\EE^*$. This interpretation will be developed in the next section.

\section{Iterated polarization operators}
\label{sec:polarization}

\subsection{Linear forms and contraction operators}

Throughout this section we assume $v\geq2$, by Remark \ref{Remark} we know that $M_v$ is concentrated in positive degrees. Since the scroll is embedded by the complete tautological linear system, restriction and the projective bundle formula identify
\[
 R_1\simeq H^0(S,\OO_S(H))\simeq H^0(\PP^1,\EE).
\]
A general linear form $L$ thus corresponds to a nowhere vanishing section $s=(f,g)$ of $\EE$, where $f$ and $g$ are binary forms of degrees $a$ and $b$, respectively. 

By (\ref{eq:defM}), for $n\geq1$, multiplication by $L$ from $(M_v)_{n-1}$ to $(M_v)_n$ is identified with the map on first cohomology induced by
\[
 \Sym^{n-1}\EE\otimes\OO_{\PP^1}(-v)
 \xrightarrow{\,\cdot s\,}
 \Sym^n\EE\otimes\OO_{\PP^1}(-v).
\]
By Serre duality on $\PP^1$, its transpose is induced on global sections by the dual bundle morphism, twisted by $\OO_{\PP^1}(v-2)$.

We describe this dual morphism explicitly. For a vector space $V$ over $k$, use the apolar pairing between $\Sym^n V^*$ and $\Sym^n V$ given by
\[
 \langle P,Q\rangle_n=Q(\partial_X,\partial_Y)P(X,Y),
\]
where $X,Y$ are the dual coordinates associated with a basis of $V$, and $Q$ is written in the corresponding basis of $V$. It is perfect in characteristic zero: in the monomial bases the nonzero diagonal entries are $(n-i)!i!$, for $0\leq i\leq n$. 

For a local section $s$ of $\EE$, let $D_s$ denote the derivation of the symmetric algebra of $\EE^*$ determined by evaluation on $s$ in degree one. In a local frame in which $s=(f,g)$, it is given by
\[
 D_s=f\frac{\partial}{\partial X}+g\frac{\partial}{\partial Y}.
\]
The apolar pairing satisfies
\[
 \langle P,sQ\rangle_n=\langle D_sP,Q\rangle_{n-1}.
\]
Thus, with this normalization the transpose of multiplication by $L$ is precisely the map induced by $D_s$. Iterating and recalling (\ref{eq:dual-spaces}), we obtain the following identification for every $n\geq m\geq1$:
\begin{equation}\label{eq:dual-lefschetz}
 (L^m)^*:W_{v,n}\longrightarrow W_{v,n-m}.
\end{equation}

\subsection{The kernel of an iterated contraction}

The following observation is the main tool in our approach. It is independent of the splitting of the bundle.

\begin{proposition}\label{prop:contraction-kernel}
Let $E$ be a rank-two vector bundle on a smooth curve over $k$, and let $s$ be a nowhere vanishing section of $E$. For $n\geq m\geq1$, there is an exact sequence
\begin{equation}\label{eq:contraction-sequence}
\begin{split}
0\longrightarrow &(\det E^*)^{\otimes(n-m+1)}\otimes\Sym^{m-1}E^*\\
\longrightarrow &\Sym^n E^*\xrightarrow{D_s^m}\Sym^{n-m}E^*\longrightarrow0.
\end{split}
\end{equation}
\end{proposition}
\begin{proof}
Evaluation on $s$ gives a surjective morphism $E^*\to\OO$ with line bundle kernel $A$. Taking determinants in the exact sequence
\[
 0\longrightarrow A\longrightarrow E^*\xrightarrow{\,s\,}\OO\longrightarrow0
\]
identifies $A$ with $\det E^*$. Multiplication in the symmetric algebra defines a natural morphism
\[
 A^{\otimes(n-m+1)}\otimes\Sym^{m-1}E^*\longrightarrow\Sym^n E^*.
\]
We claim that this is injective and that its image is the kernel of $D_s^m$.

Both assertions can be checked locally. Choose a frame $X,Y$ of $E^*$ such that $X$ generates $A$ and $Y(s)=1$. Then $D_sX=0$ and $D_sY=1$, thus $D_s=\partial/\partial Y$. On monomials we have
\[
 D_s^m(X^{n-j}Y^j)=
 \begin{cases}
 0,&j<m,\\
 \dfrac{j!}{(j-m)!}X^{n-j}Y^{j-m},&j\geq m.
 \end{cases}
\]
Since the displayed coefficients are invertible in $k$, the morphism is surjective, and its kernel is freely generated by the monomials $X^{n-j}Y^j$ with $0\leq j\leq m-1$. These are exactly the degree-$n$ monomials divisible by $X^{n-m+1}$. They are the images of a local basis of $A^{\otimes(n-m+1)}\otimes\Sym^{m-1}E^*$ under multiplication. This proves the claim and the exactness of \eqref{eq:contraction-sequence}.
\end{proof}

\subsection{Application to rational normal scrolls}

Return to $\EE=\OO_{\PP^1}(a)\oplus\OO_{\PP^1}(b)$, and set
\[
 A_{v,n}=\Sym^n\EE^*\otimes\OO_{\PP^1}(v-2).
\]
Thus $W_{v,n}=H^0(\PP^1,A_{v,n})$. Applying Proposition~\ref{prop:contraction-kernel} and twisting by $\OO_{\PP^1}(v-2)$ gives an exact sequence
\begin{equation}\label{eq:scroll-contraction}
 0\longrightarrow K_{v,n,m}\longrightarrow A_{v,n}
 \xrightarrow{D_s^m} A_{v,n-m}\longrightarrow0,
\end{equation}
where
\[
 K_{v,n,m}=\Sym^{m-1}\EE^*\otimes
 \OO_{\PP^1}(v-2-(n-m+1)d).
\]
Here we used $\det\EE^*=\OO_{\PP^1}(-d)$. Since
\[
 \Sym^{m-1}\EE^*=\bigoplus_{i=0}^{m-1}
 \OO_{\PP^1}(-(m-1)a-i(b-a)),
\]
we obtain the explicit splitting
\begin{equation}\label{eq:kernel-splitting}
 \boxed{K_{v,n,m}\simeq\bigoplus_{i=0}^{m-1}
 \OO_{\PP^1}(v-2-nd+(m-1)b-i(b-a)).}
\end{equation}
Its isomorphism class is independent of the chosen nowhere vanishing section $s$.

Taking cohomology in \eqref{eq:scroll-contraction} and using \eqref{eq:dual-lefschetz}, we obtain
\begin{equation}\label{eq:kernel-global}
 \ker (L^m)^*\simeq H^0(\PP^1,K_{v,n,m})
\end{equation}
and an exact sequence
\[
 0\longrightarrow\operatorname{coker}\bigl((L^m)^*\bigr)
 \longrightarrow H^1(\PP^1,K_{v,n,m})
 \longrightarrow H^1(\PP^1,A_{v,n}).
\]
In particular, the transpose has maximal rank whenever either $H^0(K_{v,n,m})$ or $H^1(K_{v,n,m})$ vanishes. These observations will be used in the next two sections to study the Weak and Strong Lefschetz Properties, respectively.

\section{The Weak Lefschetz Property}
\label{sec:wlp}

We now apply the kernel description of Section~\ref{sec:polarization} to multiplication by a single linear form. 

\begin{theorem}\label{thm:wlp}
Let $S=S(a,b)$ be a smooth rational normal surface scroll, with $1\leq a\leq b$. Then the Hartshorne--Rao module of every nonzero effective divisor on $S$ satisfies the Weak Lefschetz Property.
\end{theorem}
\begin{proof}
By Proposition~\ref{prop:rao-reduction}, it suffices to prove that $M_v$ satisfies the WLP for every integer $v$. Combining Proposition~\ref{prop:duality} and Corollary~\ref{cor:acm}, we may assume that $v\geq2$. By Remark \ref{Remark}, $M_v$ is concentrated in nonnegative degrees.

Choose a linear form $L$ corresponding to a nowhere vanishing section $s$ of $\EE$. For every $n\geq1$, the specialization of \eqref{eq:scroll-contraction} to $m=1$ gives the exact sequence
\[
 0\longrightarrow\OO_{\PP^1}(v-2-nd)
 \longrightarrow A_{v,n}\xrightarrow{D_s} A_{v,n-1}
 \longrightarrow0.
\]
Set $q=v-2-nd$. Taking cohomology and using \eqref{eq:dual-lefschetz}, we obtain an exact sequence
\[
\begin{split}
0\longrightarrow H^0(\PP^1,\OO_{\PP^1}(q))
 &\longrightarrow W_{v,n}\xrightarrow{L^*}W_{v,n-1}\\
 &\longrightarrow H^1(\PP^1,\OO_{\PP^1}(q)).
\end{split}
\]
If $q\leq-1$, then $H^0(\PP^1,\OO_{\PP^1}(q))=0$, so $L^*$ is injective. If $q\geq-1$, then $H^1(\PP^1,\OO_{\PP^1}(q))=0$, so $L^*$ is surjective. These two cases exhaust all possibilities, and for $q=-1$ the map is an isomorphism.

Consequently, the transpose map
\[
 L:(M_v)_{n-1}\longrightarrow(M_v)_n
\]
has maximal rank for every $n\geq1$.  Since the same argument applies to every $L$ in the nonempty open subset corresponding to nowhere vanishing sections of $\EE$, the assertion follows.
\end{proof}

\begin{remark}\label{rem:wlp-direction}
For $v\geq2$, the proof also determines the direction of the Lefschetz maps: the map $L:(M_v)_{n-1}\to(M_v)_n$ is injective if $nd\leq v-1$ and surjective if $nd\geq v-1$. At equality it is an isomorphism. Thus the Hilbert function is weakly increasing up to the transition and weakly decreasing thereafter. The key point is that the kernel of a single contraction is a line bundle, regardless of the splitting type of $\EE$. For iterated contractions the kernel generally has higher rank, and its splitting type becomes relevant, as we shall see in the next section.
\end{remark}

\section{The Strong Lefschetz Property}
\label{sec:slp}

We retain the notation of the preceding sections. By Proposition~\ref{prop:duality} and Corollary~\ref{cor:acm}, we may assume that $v\geq2$. We fix a linear form $L$ corresponding to a nowhere vanishing section $s=(f,g)$ of $\EE$.

\subsection{Ranks of iterated Lefschetz maps}

\begin{theorem}\label{thm:rank}
For every $n\geq m\geq1$, the rank of the multiplication map
$L^m:(M_v)_{n-m}\to(M_v)_n$ is
\begin{equation}\label{eq:rank-formula}
 h_v(n)-\sum_{i=0}^{m-1}[v-1-nd+(m-1)b-i(b-a)]_+.
\end{equation}
In particular, these ranks are independent of the choice of the nowhere vanishing section $s$.
Moreover, the map fails to have maximal rank if and only if
\begin{equation}\label{eq:necessary-failure}
	nd-(m-1)b+2\leq v\leq nd-(m-1)a.
\end{equation}
\end{theorem}
\begin{proof}
By \eqref{eq:kernel-global}, the kernel of the transpose of the multiplication map is $H^0(\PP^1,K_{v,n,m})$. Its dimension is computed from \eqref{eq:kernel-splitting}, using $h^0(\OO_{\PP^1}(q))=[q+1]_+$. Subtracting this dimension from $\dim W_{v,n}=h_v(n)$ gives \eqref{eq:rank-formula}.

We now prove the maximal-rank criterion. 
\par
\noindent\emph{Step 1. Necessity of the numerical condition.} Write $T=L^m:(M_v)_{n-m}\to(M_v)_n$.
If $T$ fails to have maximal rank, the long exact sequence associated to \eqref{eq:scroll-contraction} implies
\[
H^0(K_{v,n,m})\neq0,\qquad H^1(K_{v,n,m})\neq0.
\]
Notice that the second nonvanishing is so far only a necessary condition.

Since $b-a\geq0$, the largest and smallest degrees of the line bundle summands in \eqref{eq:kernel-splitting} are respectively
\[
q_{\max}=v-2-nd+(m-1)b,\qquad
q_{\min}=v-2-nd+(m-1)a.
\]
On $\PP^1$, a line bundle of degree $q$ has nonzero global sections exactly when $q\geq0$, and nonzero first cohomology exactly when $q\leq-2$. Consequently,
\[
\begin{aligned}
	H^0(K_{v,n,m})\neq0 &\iff v\geq nd-(m-1)b+2,\\
	H^1(K_{v,n,m})\neq0 &\iff v\leq nd-(m-1)a.
\end{aligned}
\]
The simultaneous nonvanishing is therefore equivalent to \eqref{eq:necessary-failure}. This proves necessity.
\smallskip
\par
\noindent\emph{Step 2. Sufficiency of the numerical condition.}
Assume now \eqref{eq:necessary-failure}. By Step~1 the kernel of $T^*$ is nonzero. To show that its cokernel is also nonzero, let us look at
the long exact cohomology sequence 
\[
\begin{aligned}
	0\to H^0(K_{v,n,m})\to H^0(A_{v,n})
	&\xrightarrow{T^*} H^0(A_{v,n-m})\\
	&\xrightarrow{\delta} H^1(K_{v,n,m})\\
	&\xrightarrow{\gamma} H^1(A_{v,n})
	\to H^1(A_{v,n-m})\to0.
\end{aligned}
\]
We shall prove that
$h^1(K_{v,n,m})>h^1(A_{v,n})$, which forces $\gamma$ to have nonzero kernel and $\delta$ to have a nonzero image.
Set $p=n-m$, $c=v-2$ and $e=b-a$. The splittings of the two bundles are
\[
A_{v,n}=\bigoplus_{j=0}^n\OO_{\PP^1}(\alpha_j),
\qquad K_{v,n,m}=\bigoplus_{i=0}^{m-1}\OO_{\PP^1}(\beta_i),
\]
where $\alpha_j=c-na-je$ and
\[
\begin{aligned}
	\beta_i&=c-nd+(m-1)b-ie\\
	&=c-na-(p+1)b-ie.
\end{aligned}
\]
In particular, for $0\leq i\leq m-1$,
\[
\alpha_{p+1+i}-\beta_i
=(p+1)(b-e)=(p+1)a>0.
\]
The indices $p+1+i$ run precisely from $p+1$ to $n$, so this pairs every summand of $K_{v,n,m}$ with one of the last $m$ summands of $A_{v,n}$. 
\par\noindent
The lower bound in \eqref{eq:necessary-failure} gives
$c\geq nd-(m-1)b=na+(p+1)b$. Hence for $0\leq j\leq p$,
\[
\alpha_j\geq(p+1)b-je\geq(p+1)b-pe=b+pa>0.
\]
The first $p+1$ summands of $A_{v,n}$ therefore contribute nothing to its first cohomology. Thus
\[
h^1(A_{v,n})=\sum_{i=0}^{m-1}[-\alpha_{p+1+i}-1]_+.
\]
Put $t=(p+1)a>0$. Using $\alpha_{p+1+i}=\beta_i+t$, we obtain
\[
\begin{aligned}
	h^1(K_{v,n,m})-h^1(A_{v,n})
	&=\sum_{i=0}^{m-1}\bigl([-\beta_i-1]_+
	-[-\beta_i-t-1]_+\bigr)\\
	&=\sum_{i=0}^{m-1}\min\{t,[-\beta_i-1]_+\}.
\end{aligned}
\]
Here the last equality follows from the elementary identity
$[x]_+-[x-t]_+=\min\{t,[x]_+\}$ for $t>0$.
Every summand is nonnegative. Moreover, the upper bound in
\eqref{eq:necessary-failure} implies $\beta_{m-1}\leq-2$, so the summand with $i=m-1$ is strictly positive. We conclude that
\[
h^1(K_{v,n,m})>h^1(A_{v,n}).
\]
It follows by rank-nullity that
\[
\dim \text{coker} T^*=\dim\ker\gamma\geq h^1(K_{v,n,m})-h^1(A_{v,n})>0.
\]
This proves sufficiency and completes the proof.
\end{proof}

\subsection{Powers of binary complete intersection ideals}

We believe that the results in this section are well known to experts; however, we have chosen to include a proof, both because we are not aware of a suitable reference and in order to be reasonably self-contained.

Set $B=k[x,y]$, with its standard grading, and write $B_j=0$ for $j<0$. The components $f\in B_a$ and $g\in B_b$ of $s$ have no common zero on $\PP^1$, hence are relatively prime. Thus $J=(f,g)$ is a homogeneous complete intersection ideal of height two in $B$.

\begin{lemma}\label{lem:powers-ci}
For every $n\geq1$, the ideal $J^n$ has a minimal graded free resolution
\begin{equation}\label{eq:powers-resolution}
\begin{split}
0\longrightarrow\bigoplus_{i=0}^{n-1}B(-na-b-i(b-a))
&\longrightarrow\bigoplus_{i=0}^{n}B(-na-i(b-a))\\
&\longrightarrow J^n\longrightarrow0.
\end{split}
\end{equation}
The first degree of a nonzero syzygy among the displayed generators is $na+b$, and the last degree in which $B/J^n$ is nonzero is $nb+a-2$.
\end{lemma}
\begin{proof}
We divide the proof into three steps.

\smallskip
\noindent\emph{Step 1. Generation of the syzygy module.}
The ideal $J^n$ is generated by the elements
\[
q_i=f^{n-i}g^i,\qquad 0\leq i\leq n,
\]
whose degrees are $na+i(b-a)$. Let $e_i$ denote the corresponding
basis elements of the graded free module
$F_n=\bigoplus_{i=0}^n B(-na-i(b-a))$, and let
$\varepsilon_n:F_n\to J^n$ send $e_i$ to $q_i$.
For $0\leq i<n$, set
\[
r_i=g e_i-f e_{i+1}.
\]
Since $gq_i=fq_{i+1}$, each $r_i$ belongs to the kernel of
$\varepsilon_n$ and has degree $na+b+i(b-a)$.

We prove by induction on $n$ that these elements generate the entire
kernel. For $n=0$, the map $B\to J^0=B$ is the identity, so there
are no relations. Now let $n\geq1$ and consider an arbitrary relation
\[
\sum_{i=0}^n P_i f^{n-i}g^i=0,\qquad P_i\in B.
\]
Reducing modulo $(f)$ gives $P_ng^n\equiv0\pmod f$.
Since $f$ and $g$ are relatively prime, $f$ divides $P_n$.
Write $P_n=fQ$. Adding $Qr_{n-1}$ to the relation vector eliminates
its last coefficient, giving
\[
\sum_{i=0}^{n-2}P_i e_i+(P_{n-1}+Qg)e_{n-1}.
\]
Its image under $\varepsilon_n$ is still zero. Every remaining
$q_i$ is divisible by $f$; cancelling this nonzero factor in the
integral domain $B$ yields
\[
\sum_{i=0}^{n-2}P_i f^{n-1-i}g^i
+(P_{n-1}+Qg)g^{n-1}=0.
\]
This is a relation among the generators of $J^{n-1}$. By the
induction hypothesis its coefficient vector is a linear combination
of the consecutive relations with indices $0,\ldots,n-2$.
Under the identification of the first $n$ basis elements with
those of $F_{n-1}$ (ignoring the common grading shift), these are
precisely $r_0,\ldots,r_{n-2}$. Subtracting $Qr_{n-1}$ recovers
the original relation. This proves the generation assertion.
For $n=1$, the sums with upper index $n-2$ are understood to be empty.

\smallskip
\noindent\emph{Step 2. Freeness and minimality.}
Suppose that $\sum_{i=0}^{n-1} A_i r_i=0$. Comparing the
coefficient of $e_0$ gives $gA_0=0$, hence $A_0=0$.
For $1\leq j<n$, the coefficient of $e_j$ is
$gA_j-fA_{j-1}$. Successively, we obtain $A_j=0$ for every $j$.
Thus the $r_i$ are freely independent over $B$. Together with
Step~1, this gives the exact sequence \eqref{eq:powers-resolution},
with the first map sending its $i$-th basis element to $r_i$.
All entries of this map belong to the homogeneous maximal ideal
$(x,y)$, since $a,b\geq1$. By the graded minimality criterion,
the resolution is minimal. In particular, because $b\geq a$,
the least shift of the first free module is $na+b$.
This is exactly the first degree in which a nonzero syzygy occurs.

\smallskip
\noindent\emph{Step 3. The last nonzero degree of the quotient.}
Appending $B\to B/J^n$ to \eqref{eq:powers-resolution} gives
a graded free resolution of $B/J^n$. Since the Hilbert series
of $B(-q)$ is $t^q/(1-t)^2$, additivity gives
\[
H_{B/J^n}(t)=\frac{N(t)}{(1-t)^2},
\]
where
\[
N(t)=1-\sum_{i=0}^n t^{na+i(b-a)}
+\sum_{i=0}^{n-1}t^{na+b+i(b-a)}.
\]
The largest exponent in the negative sum is $nb$, whereas
in the positive sum it is
\[
na+b+(n-1)(b-a)=nb+a.
\]
Since $a>0$, no term of the negative sum can cancel the
coefficient of $t^{nb+a}$. Thus $\deg N=nb+a$.

As $J$ has height two, $B/J^n$ has finite length, so its
Hilbert series is a nonzero polynomial. The identity
$N(t)=(1-t)^2 H_{B/J^n}(t)$ therefore gives
\[
\deg H_{B/J^n}=nb+a-2.
\]
Finally, writing $A=B/J^n$, we have $A_{j+1}=B_1A_j$ for
all $j\geq0$.
Consequently, if $A_j=0$ for some $j\geq0$, all subsequent
components vanish. Since $A_0=k$ and the last nonzero component
has degree $nb+a-2$, we conclude that
\[
(B/J^n)_j\neq0\quad\Longleftrightarrow\quad
0\leq j\leq nb+a-2.
\]
This completes the proof.
\end{proof}

\subsection{Reduction to the initial graded component}

We first analyze the maps whose source is $(M_v)_0$. Set $c=v-2$ and recall from \eqref{eq:dual-spaces} that
\[
W_{v,n}=H^0(\PP^1,\operatorname{Sym}^n\EE^*(c)).
\]
The splitting $\EE^*=\mathcal O_{\PP^1}(-a)\oplus\mathcal O_{\PP^1}(-b)$ gives
\[
\operatorname{Sym}^n\EE^*(c)
=\bigoplus_{i=0}^n\mathcal O_{\PP^1}(c-na-i(b-a)),
\]
where the $i$-th summand corresponds to the formal monomial $X^{n-i}Y^i$. Choose homogeneous coordinates $x,y$ on the base $\PP^1$ and write $B=k[x,y]$. We obtain
\[
W_{v,n}=\bigoplus_{i=0}^n B_{c-na-i(b-a)},
\qquad W_{v,0}=B_c.
\]
Thus a section in $W_{v,n}$ can be represented formally as
\[
P=\sum_{i=0}^n P_i(x,y)X^{n-i}Y^i,
\qquad P_i\in B_{c-na-i(b-a)}.
\]
Here $x,y$ are coordinates on the base, whereas $X,Y$ are formal variables describing the symmetric powers of the dual bundle. The section $s=(f,g)$ associated with $L$ has $f\in B_a$ and $g\in B_b$. By Section~\ref{sec:polarization}, the transpose of $L^n:(M_v)_0\to(M_v)_n$ is induced by the iterated contraction $D_s^n$. Since $D_s=f\partial_X+g\partial_Y$ acts only on the formal variables, we have
\[
D_s^n(P)=n!\sum_{i=0}^n P_i f^{n-i}g^i.
\]
Each term on the right has degree $c$, since
\[
c-na-i(b-a)+(n-i)a+ib=c.
\]
In particular, this is a map from $W_{v,n}$ to $W_{v,0}=B_c$. The scalar $n!$ is invertible because the characteristic is zero.

Now set $J=(f,g)\subset B$. Since $s$ is nowhere vanishing, $f$ and $g$ have no common zero on $\PP^1$ and are relatively prime. The generators of $J^n$ are $f^{n-i}g^i$ for $0\leq i\leq n$, and hence
\[
(J^n)_c=\sum_{i=0}^n B_{c-na-i(b-a)} f^{n-i}g^i.
\]
Consequently the transpose of the Lefschetz map, up to a nonzero scalar depending on the pairing, is the degree-$c$ component of the graded $B$-linear map
\[
\bigoplus_{i=0}^n B(-na-i(b-a))\longrightarrow B,
\qquad e_i\longmapsto f^{n-i}g^i.
\]
This map factors through the presentation of $J^n$ in \eqref{eq:powers-resolution}, followed by the inclusion $J^n\subset B$. Its image in degree $c$ is $(J^n)_c$ and its cokernel in that degree is $(B/J^n)_c$. Its kernel is the degree-$c$ component of the syzygy module in Lemma~\ref{lem:powers-ci}. 

By Lemma~\ref{lem:powers-ci}, the transpose has nonzero kernel if and only if $c\geq na+b$, and nonzero cokernel if and only if $c\leq nb+a-2$. Therefore
\begin{equation}\label{eq:initial-failure}
 L^n:(M_v)_0\to(M_v)_n\text{ fails maximal rank}
 \quad\Longleftrightarrow\quad na+b+2\leq v\leq nb+a.
\end{equation}

\begin{proposition}\label{prop:initial-component}
Assume $v\geq 2$. The module $M_v$ satisfies the Strong Lefschetz Property if and only if all the maps $L^n:(M_v)_0\to(M_v)_n$, for $n\geq1$, have maximal rank.
\end{proposition}
\begin{proof}
	The necessity is immediate. Conversely, suppose
	that the map
	\[
	L^m:(M_v)_{n-m}\longrightarrow(M_v)_n
	\]
	fails to have maximal rank for some $n\geq m\geq1$.
	By \eqref{eq:necessary-failure}, we have
	\[
	nd-(m-1)b+2\leq v\leq nd-(m-1)a.
	\]
	Set $p=n-m$. Since $d=a+b$, the preceding
	inequalities can be rewritten as
	\[
	ma+b+pd+2\leq v\leq mb+a+pd.
	\]
	We now set
	\[
	r=m+2p=2n-m.
	\]
	Since $a\leq b$, we have $2a\leq d\leq2b$.
	Consequently,
	\[
	ra+b+2
	=ma+b+2pa+2
	\leq ma+b+pd+2
	\leq v,
	\]
	and
	\[
	v\leq mb+a+pd
	\leq mb+a+2pb
	=rb+a.
	\]
	We thus obtain
	\[
	ra+b+2\leq v\leq rb+a.
	\]
	By \eqref{eq:initial-failure}, the map
	\[
	L^r:(M_v)_0\longrightarrow(M_v)_r
	\]
	also fails to have maximal rank.
	This proves the assertion.
\end{proof}

\subsection{Numerical characterization}

\begin{theorem}\label{thm:slp-numerical}
Assume $v\geq2$. The module $M_v$ satisfies the Strong Lefschetz Property if and only if there is no integer $n\geq1$ such that
\begin{equation}\label{eq:forbidden-interval}
 na+b+2\leq v\leq nb+a.
\end{equation}
\end{theorem}
\begin{proof}
Combine Proposition~\ref{prop:initial-component} with \eqref{eq:initial-failure}.
\end{proof}

\begin{corollary}\label{cor:slp-curves}
Let $C$ be a nonzero effective divisor of class $uH+vF$ on $S(a,b)$, and set $w=\max\{v,2-d-v\}$. Then $M(C)$ satisfies the Strong Lefschetz Property if and only if
\[
 w\notin\bigcup_{n\geq1}[na+b+2,nb+a]_{\mathbb Z},
\]
where an interval with lower endpoint larger than its upper endpoint is understood to be empty.
\end{corollary}
\begin{proof}
If $w\leq1$, Corollary~\ref{cor:acm} shows that $M(C)=0$, and the numerical condition is automatically satisfied. Otherwise, Proposition~\ref{prop:rao-reduction} and Proposition~\ref{prop:duality} reduce the assertion to Theorem~\ref{thm:slp-numerical} with parameter $w\geq2$.
\end{proof}

\section{Balanced and unbalanced scrolls}
\label{sec:balanced}

\subsection{A cohomological characterization of balanced scrolls}

We call $S(a,b)$ balanced if $a=b$, that is, if $\EE$ is a direct sum of two line bundles of the same degree. In this case $S$ is isomorphic to $\PP^1\times\PP^1$, with the embedding given by a line bundle of bidegree $(a,1)$, up to interchanging the factors.

\begin{theorem}\label{thm:balanced}
The following conditions are equivalent:
\begin{enumerate}
\item $a=b$;
\item the Hartshorne--Rao module of every nonzero effective divisor on $S$ satisfies the Strong Lefschetz Property;
\item the Hartshorne--Rao module of every smooth irreducible curve on $S$ satisfies the Strong Lefschetz Property.
\end{enumerate}
\end{theorem}
\begin{proof}
If $a=b$, the intervals in Corollary~\ref{cor:slp-curves} are all empty, since their lower endpoint exceeds their upper endpoint by two. Thus (1) implies (2), and (2) clearly implies (3).

Suppose now that $a<b$. Choose an integer $n\geq1$ such that $(n-1)(b-a)\geq2$, and set $v=na+b+2$. Then $v\leq nb+a$, so Theorem~\ref{thm:slp-numerical} shows that $M_v$ does not satisfy the Strong Lefschetz Property. For any $u\geq1$, the line bundle $\OO_S(uH+vF)$ is very ample: $\OO_S(uH)$ is very ample and $\OO_S(vF)$ is globally generated, since $v>0$. By Bertini's theorem a general member $C$ of this linear system is smooth and irreducible. Proposition~\ref{prop:rao-reduction} gives $M(C)\simeq M_v(-u)$, so $M(C)$ fails the Strong Lefschetz Property. This proves that (3) implies (1).
\end{proof}

\subsection{Numerical thresholds}

Assume henceforth that $a<b$, and put $e=b-a$. For $n\geq1$ write
\[
 I_n=[\ell_n,r_n]_{\mathbb Z},\qquad
 \ell_n=na+b+2,\qquad r_n=nb+a.
\]
By Theorem~\ref{thm:slp-numerical}, the exceptional parameters $v\geq2$ for which $M_v$ fails the Strong Lefschetz Property form precisely the union of the $I_n$.

\begin{proposition}\label{prop:thresholds}
Set
\[
 n_0=1+\left\lceil\frac{2}{e}\right\rceil,
 \qquad N=\left\lceil\frac{b+1}{e}\right\rceil.
\]
The smallest parameter for which the Strong Lefschetz Property fails is $\ell_{n_0}=n_0a+b+2$. The smallest integer $T$ such that the property fails for every $v\geq T$ is $T=\ell_N=Na+b+2$.
More precisely, the set of parameters $v\geq2$ for which $M_v$ satisfies the Strong Lefschetz Property is
\begin{equation}\label{eq:allowed-parameters}
 [2,\ell_{n_0}-1]_{\mathbb Z}
 \ \cup\!\bigcup_{n=n_0}^{N-1}
 [r_n+1,\ell_{n+1}-1]_{\mathbb Z}.
\end{equation}
\end{proposition}
\begin{proof}
The interval $I_n$ is nonempty if and only if $(n-1)e\geq2$, or equivalently $n\geq n_0$. 

Two consecutive nonempty intervals overlap or are adjacent precisely when $\ell_{n+1}\leq r_n+1$, which is equivalent to $ne\geq b+1$, that is $n\geq N$. Since $b+1=a+e+1\geq e+2$, we have $N\geq n_0$. Thus the union of the intervals with $n\geq N$ consists of all integers at least $\ell_N$. For $n_0\leq n<N$, consecutive intervals are separated by a nonempty gap, consisting of the integers from $r_n+1$ to $\ell_{n+1}-1$. This gives \eqref{eq:allowed-parameters}. 
\end{proof}

\subsection{Examples}

The following three examples illustrate the possible occurrence of gaps in the set of parameters for which the Strong Lefschetz Property fails. We assume $v\geq 2$.

\medskip\noindent\textit{The cubic scroll $S(1,2)$.}
Here $n_0=N=3$. The Strong Lefschetz Property holds precisely for $2\leq v\leq6$. For the first failure, $v=7$, formula \eqref{eq:hilbert-function} gives $h_7(0)=h_7(3)=6$. By Theorem~\ref{thm:rank}, the map $L^3:(M_7)_0\to(M_7)_3$ has rank five: its transpose has a one-dimensional kernel, since $K_{7,3,3}\simeq\OO\oplus\OO(-1)\oplus\OO(-2)$ on $\PP^1$.

\medskip\noindent\textit{The scroll $S(2,3)$.}
Here $n_0=3$ and $N=4$. The first forbidden interval is $I_3=[11,11]_{\mathbb Z}$, whereas the intervals with $n\geq4$ cover all integers at least $13$. Thus the allowed parameters are $2\leq v\leq10$ and $v=12$. In particular, the Strong Lefschetz Property may hold again after its first failure.

\medskip\noindent\textit{The scroll $S(3,4)$.}
Here $n_0=3$ and $N=5$. The first two forbidden intervals are $I_3=[15,15]_{\mathbb Z}$ and $I_4=[18,19]_{\mathbb Z}$, while all integers at least $21$ are forbidden. Hence the allowed parameters are $2\leq v\leq14$, $v=16,17$, and $v=20$. This example exhibits two distinct gaps between forbidden intervals.

These examples show that, although the Weak Lefschetz Property holds uniformly, the Strong Lefschetz Property depends in a more subtle way on the numerical class of the curve and the splitting type of the scroll.

\bigskip

\noindent
\textsc{Davide Franco}\\
Dipartimento di Matematica e Applicazioni ``Renato Caccioppoli''\\
Universit\`a degli Studi di Napoli Federico II\\
Via Cintia, Monte S. Angelo I, 80126 Napoli, Italy\\
\textit{E-mail address:} \href{mailto:davide.francol@unina.it}
{\texttt{davide.franco@unina.it}}
\end{document}